\documentclass[11pt,letterpaper,twoside,leqno]{amsart}

\usepackage{amssymb,mathtools}
\usepackage{tabularx,booktabs}
\usepackage[table]{xcolor}

\definecolor{answer}{HTML}{116050}
\definecolor{pending}{HTML}{914A11}
\definecolor{focus}{HTML}{FFF1D8}

\usepackage[
  letterpaper,
  textwidth=6.5in,
  textheight=680pt,
  top=70pt,
  headheight=8pt,
  headsep=14pt,
  footskip=12pt
]{geometry}
\usepackage[unicode,hidelinks]{hyperref}
\hypersetup{
  pdftitle={Finite-dimensional l1 geometry and degrees of non-reflexivity},
  pdfauthor={Rui Liu and Jie Shen},
  pdfsubject={An announcement for mathematical discussion only.
    Question 5 of J. Lindenstrauss}
}

\newtheorem{lem}{Lemma}
\newtheorem*{theorem}{Theorem}
\newtheorem*{corollary}{Corollary}

\newcommand{\N}{\mathbb N}
\newcommand{\R}{\mathbb R}
\newcommand{\F}{\mathcal F}
\newcommand{\I}{\mathcal I}
\newcommand{\Pcal}{\mathcal P}
\newcommand{\bad}{\mathcal B}
\newcommand{\sgnset}{\Sigma}
\newcommand{\TV}{\operatorname{var}}
\newcommand{\ind}{\mathbf{1}}
\newcommand{\frin}{\prec_{\mathrm f}}
\newcommand{\nfrin}{\not\prec_{\mathrm f}}

\title[Finite-dimensional \(\ell_1\) geometry and degrees of non-reflexivity]
  {Finite-dimensional \(\ell_1\) geometry and degrees of non-reflexivity}

\author{Rui Liu}
\address{School of Mathematical Sciences and LPMC, Nankai University,
  Tianjin 300071, P.R. China}
\email{ruiliu@nankai.edu.cn}

\author{Jie Shen}
\address{School of Mathematical Sciences and LPMC, Nankai University,
  Tianjin 300071, P.R. China}
\email{1710064@mail.nankai.edu.cn}

\date{December 14, 2026}
\thanks{The authors were partially supported by the National Natural Science
  Foundation of China (Grant Nos.~12471131 and~12071230).}

\begin{document}

  \begin{abstract}
    For every \(k\geq1\), we construct a separable real Banach space \(X\)
    for which the \(k\)-fold iterated bidual quotient is nonzero
    and \(\ell_1^{2^k+1}\) is not finitely representable in \(X\).
    For \(k=2\), this gives a space \(X\) for which \(X^{**}/X\) is non-reflexive
    and \(X\) contains no almost isometric copies of \(\ell_1^5\).
    Thus the four-dimensional result of Davis and Lindenstrauss is best possible.
  \end{abstract}

  \maketitle
  \vspace{-1.45em}

  \begingroup
    \small
    \noindent\textbf{Authors' note.}
    Joram Lindenstrauss gave a talk entitled \emph{Some open problems in Banach space theory}
    at the S\'eminaire Choquet on April~8, 1976.
    His nine-page report~\cite{L} (1975--1976, Expos\'e no.~18)
    contains eighteen numbered questions.
    While looking into which of these questions had been settled,
    we asked \mbox{GPT-6.2} (OpenAI) and \mbox{GPT-6.3~Astra} (OpenAI) to check our findings.
    The table below translates our initial notes into English.
    \mbox{GPT-6.2} (OpenAI) supplied the original data.
    Here \(X\) and \(Y\) denote infinite-dimensional Banach spaces.
    \par

    \medskip
    \begingroup
      \fontsize{9}{10.3}\selectfont
      \setlength{\tabcolsep}{4pt}
      \setlength{\defaultaddspace}{2pt}
      \newcommand{\ans}[1]{\textcolor{answer}{\textbf{#1}}\enspace}

      \noindent
      \begin{tabularx}{\linewidth}{
        @{}l
        >{\hsize=1.135\hsize\linewidth=\hsize\raggedright\arraybackslash}X
        >{\hsize=.865\hsize\linewidth=\hsize\raggedright\arraybackslash}X@{}
      }
        \toprule
        \textbf{No.}
          & \textbf{Question}
          & \textbf{Status at the time of our search} \\
        \midrule
        Q.1
          & The scalar-plus-compact problem
          & \ans{Yes.}Argyros--Haydon (2011) \\
        \addlinespace
        Q.2
          & Are there \(X,Y\) with \(\mathcal K(X,Y)=\mathcal N(X,Y)\)?
          & \ans{Yes.}Kamil John (1990), using Pisier's space \\
        \addlinespace
        Q.3
          & If \(X\) is uniformly convex, must it contain uniformly
            complemented copies of \(\ell_2^n\) for all \(n\)?
          & \ans{Yes.}Nontrivial type suffices. \\
        \addlinespace
        Q.4
          & Is there a \(p\in\{1,2,\infty\}\) for which \(X\) contains
            uniformly complemented copies of \(\ell_p^n\) for all \(n\)?
          & \ans{No.}This follows from the affirmative answer to Q.2. \\
        \addlinespace
        \rowcolor{focus}
        \rule[-4pt]{0pt}{13pt}\textbf{Q.5}
          & If \(X^{**}/X\) is non-reflexive, is \(\ell_1\) finitely
            representable in \(X\)?
          & \textcolor{pending}{\textbf{Status not yet verified.}} \\
        \addlinespace
        Q.6
          & If \(X\) is not isomorphic to a Hilbert space, must it
            have a subspace failing the AP?
          & \ans{No.}A space with the hereditary AP gives a counterexample. \\
        \addlinespace
        Q.7
          & Do \(\mathcal B(\ell_2)\) and \(H^\infty\) have the AP?
          & Szankowski (1981) for \(\mathcal B(\ell_2)\).
            For \(H^\infty\), Liu--Shen (2026, new manuscript
            awaiting independent verification). \\
        \addlinespace
        Q.8
          & Do \(\mathcal K(\ell_2)\) and \(A(\mathbb D)\) have the UAP?
          & For \(\mathcal K(\ell_2)\), by Szankowski's result.
            For \(A(\mathbb D)\), Liu--Shen (2026, as above). \\
        \addlinespace
        Q.9
          & Does the UAP pass to the dual?
          & \ans{Yes.}Heinrich \\
        \addlinespace
        Q.10
          & Must \(X\) contain an unconditional basic sequence?
          & \ans{No.}Gowers--Maurey (1993) \\
        \addlinespace
        Q.11
          & Must \(X\) contain an infinite-dimensional reflexive
            subspace or a copy of \(c_0\) or \(\ell_1\)?
          & \ans{No.}Gowers (1994) \\
        \addlinespace
        Q.12
          & If \(X\) has two inequivalent symmetric bases, must it
            have infinitely many pairwise inequivalent ones?
          & \ans{No.}Charles Read \\
        \addlinespace
        Q.13
          & Does uniform homeomorphism imply linear isomorphism?
          & \ans{No.}Ribe and Aharoni--Lindenstrauss \\
        \addlinespace
        Q.14
          & Is \(\ell_2\) uniformly homeomorphic to a bounded subset of itself?
          & \ans{Yes.}Aharoni \\
        \addlinespace
        Q.15
          & The separable quotient problem
          & \textcolor{pending}{A 2026 manuscript reports a relative
            independence result.} \\
        \addlinespace
        Q.16
          & If \(X\) is weakly Lindel\"of, does it embed into a WCG space?
          & \ans{No.}Argyros--Mercourakis (1993) \\
        \addlinespace
        Q.17
          & Is every \(C(K)\) isomorphic to some \(C(L)\) with \(L\)
            zero-dimensional?
          & \ans{No.}Koszmider and Plebanek (2004) \\
        \addlinespace
        Q.18
          & Characterize the spaces admitting an equivalent
            strictly convex norm.
          & Topological characterization by Orihuela--Smith--Troyanski (2012).
            Further progress reported in 2025. \\
        \bottomrule
      \end{tabularx}\par
    \endgroup

    \medskip
    The result presented here arose unexpectedly from our subsequent discussion of Question~5.
    GPT-6.3~Astra (OpenAI) devised the construction and carried out the entire proof.
    We took no part in designing the argument or in any of the mathematical deductions.
    Our sole role is to check the mathematical correctness of the proof.
    We circulate this note solely for mathematical discussion and do not intend to publish it.
    \par
  \endgroup

  \newpage
  \setlength{\abovedisplayskip}{5pt plus 2pt minus 2pt}
  \setlength{\belowdisplayskip}{5pt plus 2pt minus 2pt}

  All Banach spaces considered here are real.
  Recall that \(\ell_1^n\) is finitely representable in \(X\), written \(\ell_1^n\frin X\),
  if for every \(\varepsilon>0\) there is a subspace \(F\) of \(X\)
  such that \(d_{\mathrm{BM}}(F,\ell_1^n)\leq1+\varepsilon\).
  In~\cite[Question~5, p.~18-04]{L}, Lindenstrauss asked whether the non-reflexivity of \(X^{**}/X\)
  implies that \(\ell_1^n\frin X\) for every \(n\).
  He asked in particular whether this holds for \(n=5\).
  In this note, we give a negative answer to both questions.

  Denote by \(J_X\) the canonical embedding of \(X\) into \(X^{**}\) and put
  \[ R(X) = X^{**}/J_X(X),\qquad R^0(X) = X,\qquad R^{k+1}(X) = R(R^k(X)). \]
  Davis, Johnson and Lindenstrauss~\cite[Theorems~1 and~2]{DJL} showed that
  if \(R^k(X)\ne0\), then \(\ell_1^{k+1}\frin X\).
  For \(k=2\), Davis and Lindenstrauss~\cite[Corollary~1, p.~187]{DL}
  showed that \(\ell_1^4\frin X\).
  In~\cite[Problem~1, p.~188]{DL} they asked whether there is a space
  with \(2\)-structure which does not contain almost isometric copies of \(\ell_1^5\),
  or even of \(\ell_1^n\) for some \(n\).

  For sufficiently large \(n\), the existence of such a space follows
  from a result of Farahat~\cite{F}.
  For each \(k\geq1\) and \(1<p<2\), he constructed a space of type \(p\) with \(k\)-structure.
  Pisier and Xu~\cite{PX} obtained type~\(2\) and cotype~\(q\) for any \(q>2\).
  By~\cite[Theorem~1]{DJL}, for each such space \(W\) there is a space \(Z\)
  finitely representable in \(W\) such that \(R^k(Z)\ne0\).

  Let \(T_p(Z)\) denote the Rademacher type \(p\) constant of \(Z\).
  Since \(Z\) is finitely representable in \(W\), we have \(T_p(Z)\leq T_p(W)\).
  Applying the type inequality to the images of the unit vector basis of \(\ell_1^n\)
  under almost isometric embeddings, we obtain
  \[ \ell_1^n \frin Z \quad\Longrightarrow\quad n^{1-1/p} \leq T_p(Z). \]
  Thus \(\ell_1^n\nfrin Z\) for all sufficiently large \(n\).
  To obtain the same conclusion for \(n=5\) by this argument, one would need \(T_p(Z)<5^{1-1/p}\).

  We shall use the following elementary observation.
  For \(m\geq2\), \(\ell_1^m\nfrin E\) if and only if there is a \(\delta>0\)
  such that, for any \(v_1,\ldots,v_m\in S_E\),
  \begin{equation}\label{B}
    \min_{\varepsilon_i=\pm1}
    \Big\| \sum_{i=1}^m \varepsilon_i v_i \Big\|
    \leq m(1-\delta).
  \end{equation}
  \nopagebreak
  Indeed, suppose that all the sums in~\eqref{B} have norm greater than \(m-\eta\),
  where \(0<\eta<1\).
  Given scalars \(a_i\), choose the signs so that \(\varepsilon_i a_i=|a_i|\)
  and take a norm-one functional \(f\) norming \(\sum_i\varepsilon_i v_i\).
  Then \(f(\varepsilon_i v_i)>1-\eta\) for every \(i\).
  Hence \(\|\sum_i a_i v_i\|\geq(1-\eta)\sum_i|a_i|\).
  The converse follows by normalizing the images of the unit vector basis.

  James~\cite{J} constructed a non-reflexive space
  which does not contain almost isometric copies of \(\ell_1^3\).
  To pass from three to five, we shall construct, for a given Banach space \(E\),
  a space \(Y\) such that \(E\) embeds isometrically into \(R(Y)\) and
  \[ \ell_1^m \nfrin E \quad\Longrightarrow\quad \ell_1^{2m-1} \nfrin Y \]
  for a prescribed \(m\).
  Starting with \(E=\R\) and applying this construction twice,
  first with \(m=2\) and then with \(m=3\), we obtain the desired example.

  \medskip
  \noindent\textbf{The sequence space.}
  Let \(c_{00}(E)\) be the space of finitely supported sequences in \(E\),
  indexed by the positive integers.
  For \(x\in c_{00}(E)\) and \(I=[a,b)\), \(a,b\in\N\), \(a<b\), put \(\Delta_Ix=x_b-x_a\).
  For \(t>0\), define
  \[
    \phi_t(s) = \frac{(s-t)_+^2}{s} \quad (s>0),\qquad
    \phi_t(0) = 0,\qquad
    V_t(x) = \max_{\F} \sum_{I\in\F} \phi_t(\|\Delta_I x\|),
  \]
  where the maximum is taken over all finite families of disjoint intervals.
  Clearly, it suffices to consider endpoints
  up to the first integer following the support of \(x\).
  For \(1<p<\infty\), put
  \begin{equation}\label{norm}
    \|x\|_{Y_p}^p = \int_0^\infty V_t(x)\,d\mu_p(t),\qquad
    d\mu_p(t) = \frac{t^{p-2}}{c_p}\,dt,\qquad
    c_p = \int_0^1 (1-t)^2 t^{p-2}\,dt.
  \end{equation}
  Since \(\phi_t\) is nondecreasing and convex,
  the right-hand side of~\eqref{norm} is convex in \(x\).
  It is homogeneous of degree \(p\)
  since \(V_{\lambda t}(\lambda x)=\lambda V_t(x)\) for \(\lambda>0\).
  Moreover, \(\int_0^\infty\phi_t(s)\,d\mu_p(t)=s^p\).
  Taking a single interval ending past the support of \(x\),
  we obtain \(\|x\|_\infty\leq\|x\|_{Y_p}\).
  Thus~\eqref{norm} defines a norm.
  Denote the completion by \(Y_p(E)\).

  Let \(Y=Y_p(E)\).
  For \(e\in E\), put \(s_n(e)=\ind_{[1,n]}e\).
  Since at most one interval in a disjoint family has one endpoint in \([1,n]\)
  and the other outside it, \(\|s_n(e)\|_{Y_p}=\|e\|\).
  Fix a free ultrafilter \(\mathcal U\) on \(\N\)
  and define \(Te=w^*\text{-}\lim_{n\to\mathcal U}J_Ys_n(e)\).
  Then \(T:E\to Y^{**}\) is a contraction.
  Let \(Q_j:Y\to E\) be the \(j\)-th coordinate map.
  We have \(\|Q_j\|\leq1\), \(Q_j^{**}Te=J_Ee\) and, by density, \(Q_jy\to0\) for every \(y\in Y\).
  It follows that
  \[ \|e\| = \lim_j \|e-Q_j y\| \leq \|Te-J_Y y\|,\qquad y\in Y. \]
  Hence \(e\mapsto Te+J_Y(Y)\) is an isometry of \(E\) into \(R(Y)\).

  \medskip
  \noindent\textbf{Almost isometric copies of \(\ell_1^N\).}
  Fix \(N\geq2\).
  Suppose that \(\ell_1^N\frin Y_p(E)\) for a sequence of \(p\)'s decreasing to~\(1\).
  In the next two lemmas all limits are taken along this sequence.
  Put \(\sgnset=\{-1,1\}^N\) and \(H=2^N\).
  Given \(x_1,\ldots,x_N\in c_{00}(E)\), let
  \[
    y_\sigma = \frac1N \sum_{i=1}^N \sigma_i x_i,\qquad
    A(t) = \frac1N \sum_{i=1}^N V_t(x_i),\qquad
    W_\sigma(t) = V_t(y_\sigma).
  \]
  For fixed \(t>0\) and each \(\sigma\in\sgnset\),
  choose a family \(\F_\sigma\) attaining the maximum in \(W_\sigma(t)\),
  omitting the intervals which contribute zero.
  Let \(\I\) be the union of these families,
  counting an interval once for each family to which it belongs.
  For \(I\in\F_\sigma\), put
  \[ a_I = \|\Delta_I y_\sigma\|,\qquad b_{i,I} = \|\Delta_I x_i\|,\qquad \bad = \{I\in\I : \min_i b_{i,I} < a_I/2\}. \]

  \begin{lem}\label{scale}
    For each \(p\) we can choose \(x_1,\ldots,x_N\) and \(t>0\) so that \(A(t)=1\) and
    \begin{equation}\label{common}
      \sum_{\sigma\in\sgnset} (1-W_\sigma(t)) + t|\I| + \sum_{I\in\bad} a_I \longrightarrow 0.
    \end{equation}
  \end{lem}

  \begin{proof}
    Let \(L=\exp((p-1)^{-2})\).
    By our assumption and the density of \(c_{00}(E)\),
    we can choose \(x_i\) of norm one in \(Y_p(E)\)
    such that \(\|y_\sigma\|_{Y_p}^p>1-L^{-3}\) for all \(\sigma\).
    We have \(W_\sigma\leq A\) by convexity and \(\int A\,d\mu_p=1\).
    For \(c>0\),
    \[ \int_0^\infty W_\sigma(ct)\,d\mu_p(t) = c^{1-p} \|y_\sigma\|_{Y_p}^p. \]
    Thus the integral with respect to \(\mu_p\) of the nonnegative function
    \[ G(t) = \sum_\sigma \left[ L^2(A(t)-W_\sigma(t)) + W_\sigma(Lt/2) + 4(W_\sigma(t/2)-W_\sigma(t)) \right] \]
    is at most \(H[L^{-1}+(2/L)^{p-1}+4(2^{p-1}-1)]\), which tends to zero.
    We can therefore choose \(t\) with \(A(t)>0\) and \(G(t)/A(t)=o(1)\).
    Dividing \(t\) and the \(x_i\)'s by \(A(t)\), we may assume that \(A(t)=1\) and \(G(t)=o(1)\).

    For \(a>t\), we have \(\phi_{t/2}(a)-\phi_t(a)=t-3t^2/(4a)\geq t/4\).
    Using \(\F_\sigma\) in the definition of \(W_\sigma(t/2)\),
    we obtain \(t|\I|\leq4\sum_\sigma(W_\sigma(t/2)-W_\sigma(t))=o(1)\).
    Since \(\phi_{Lt/2}(a)\geq a/4\) for \(a>Lt\), it follows that
    \[ \sum_{a_I<2t} a_I + \sum_{a_I>Lt} a_I \leq 2t|\I| + 4\sum_\sigma W_\sigma(Lt/2) = o(1). \]

    It remains to consider \(I\in\bad\) with \(2t\leq a_I\leq Lt\).
    Put \(a=a_I\) and let \(r(s)=\phi_t(s)-\phi_t(a)-\phi_t'(a)(s-a)\).
    By convexity, \(r\) is nonnegative and decreasing on \([0,a]\).
    For \(s\geq t\), a direct computation gives
    \[ r(s) = \frac{t^2(s-a)^2}{sa^2},\qquad r(a/2) = \frac{t^2}{2a}. \]
    Since \(N^{-1}\sum_i b_{i,I}\geq a\) and \(b_{i,I}<a/2\) for at least one \(i\), we have
    \[
      \frac1N \sum_i \phi_t(b_{i,I}) - \phi_t(a)
      \geq \frac1N \sum_i r(b_{i,I})
      \geq \frac{t^2}{2Na}
      \geq \frac{a}{2NL^2}.
    \]
    For each \(\sigma\), the sum of the differences on the left over \(\F_\sigma\)
    is at most \(A(t)-W_\sigma(t)\), and each difference is nonnegative.
    Hence the sum of the remaining \(a_I\)'s is at most \(2NL^2\sum_\sigma(1-W_\sigma(t))=o(1)\).
    This proves~\eqref{common}.
  \end{proof}

  We next pass from the sequences \(x_i\) to unit vectors in \(E\).
  The order of these vectors will be the same for all choices of signs.

  \begin{lem}\label{blocks}
    For every \(\eta>0\) there are \(v_1,\ldots,v_N\in S_E\) such that,
    for every \(\sigma\in\sgnset\), there is a \(j\), \(0\leq j\leq N\), for which
    \begin{equation}\label{cut}
      \Big\| \sum_{i=1}^j \sigma_i v_i \Big\|
        + \Big\| \sum_{i=j+1}^N \sigma_i v_i \Big\|
        > N-\eta.
    \end{equation}
  \end{lem}

  \begin{proof}
    Choose \(x_i\) and \(t\) as in Lemma~\ref{scale}.
    Let \(\Pcal\) consist of the intervals
    between successive distinct endpoints of the members of \(\I\).
    For \(I\in\F_\sigma\), choose \(f_{\sigma,I}\in S_{E^*}\)
    such that \(f_{\sigma,I}(\Delta_I y_\sigma)=a_I\).
    For \(P\in\Pcal\), let \(g_{\sigma,P}=f_{\sigma,I}\)
    if \(P\subseteq I\in\F_\sigma\), and \(g_{\sigma,P}=0\) otherwise.
    Put
    \[ u(P) = \frac1N \sum_i \|\Delta_P x_i\|,\qquad D(P) = \sum_\sigma \big(u(P)-g_{\sigma,P}(\Delta_P y_\sigma)\big). \]
    Extend \(u\) and \(D\) additively to unions of intervals in \(\Pcal\).
    Each summand defining \(D(P)\) is nonnegative.
    Since \(s\leq\phi_t(s)+2t\) and \(|\Pcal|\leq2|\I|\),
    we have \(\sum_P u(P)\leq A(t)+2t|\Pcal|=1+o(1)\).
    Summing first over the intervals \(P\) contained in each \(I\), we get
    \begin{equation}\label{defect}
      \sum_P D(P) = H\sum_P u(P) - \sum_{I\in\I} a_I = o(1),
    \end{equation}
    since \(\sum_Ia_I\geq\sum_\sigma W_\sigma(t)=H-o(1)\).
    Moreover, \(0\leq u(I)-a_I\leq D(I)\) for every \(I\in\I\).

    We claim that we can choose \(I\in\I\setminus\bad\) such that
    \begin{equation}\label{small}
      D(I) + \sum_{J\in\I,\,J\subsetneq I} u(J) = o(u(I)).
    \end{equation}
    Indeed, define a positive operator \(S\) on \(\ell_1(\I)\)
    by \((Sz)_I=\sum_{J\in\I,\,J\subsetneq I}z_J\).
    Since every \(P\in\Pcal\) belongs to at most \(H\) members of \(\I\),
    we have \(\|S\|\leq H\) and \(S^H=0\).
    Put \(w_I=u(I)\) and \(e_I=D(I)+a_I\ind_{\bad}(I)\).
    By~\eqref{common} and~\eqref{defect},
    \[ \|w\|_1 \geq H-o(1),\qquad \|e\|_1 \leq H\sum_P D(P) + \sum_{I\in\bad} a_I = o(1). \]
    If \(cw\leq e+Sw\) along a subsequence for some \(c>0\),
    iteration gives \(w\leq\sum_{r=0}^{H-1}c^{-r-1}S^re\),
    whence \(\|w\|_1=o(1)\), a contradiction.
    Thus we can choose \(I\) with \(e_I+(Sw)_I=o(w_I)\).
    Since \(u(I)\leq D(I)+a_I\), this \(I\) does not belong to \(\bad\)
    and satisfies~\eqref{small}.

    Let \(\Pcal_0\) consist of those \(P\subseteq I\) in \(\Pcal\)
    which are contained in no \(J\in\I\) properly contained in \(I\).
    For each \(i\), by~\eqref{small} we have
    \[ \sum_{P\in\Pcal_0} \|\Delta_P x_i\| \geq b_{i,I} - N\sum_{J\in\I,\,J\subsetneq I} u(J) \geq (1/2-o(1))u(I), \]
    where we used \(b_{i,I}\geq a_I/2\) and \(a_I\geq u(I)-D(I)\).
    Since \(\sum_{P\in\Pcal_0}D(P)\leq D(I)=o(u(I))\),
    we can choose \(P_i\in\Pcal_0\) with \(q_i=\|\Delta_{P_i}x_i\|>0\)
    and \(D(P_i)=o(q_i)\).
    Put \(v_i=\Delta_{P_i}x_i/q_i\).
    For each \(\sigma\), we have
    \[ 0 \leq 1-g_{\sigma,P_i}(\sigma_i v_i) \leq N D(P_i)/q_i = o(1), \]
    since \(q_i-\sigma_i g_{\sigma,P_i}(\Delta_{P_i}x_i)\)
    is one of the nonnegative terms in \(ND(P_i)\).

    By applying the same permutation to the \(x_i\)'s and the coordinates of every \(\sigma\),
    we may assume that the \(P_i\)'s occur from left to right, allowing repetitions.
    Fix \(\sigma\).
    By the preceding inequality, each \(P_i\) is contained in some member of \(\F_\sigma\).
    By the choice of \(\Pcal_0\), any such member must contain
    the first or the last interval of \(\Pcal\) in \(I\).
    Since the members of \(\F_\sigma\) are disjoint, at most two of them occur.
    Thus, for some \(j\), the functionals \(g_{\sigma,P_i}\)
    are constant for \(i\leq j\) and for \(i>j\), respectively.
    Applying these functionals to the two sums in~\eqref{cut}
    gives the lower bound \(N-o(1)\), as desired.
  \end{proof}

  \pagebreak[3]
  We now apply Lemma~\ref{blocks} to two sets of \(m\) consecutive vectors
  having just one vector in common.

  \begin{theorem}
    Let \(m\geq2\) and suppose that \(\ell_1^m\nfrin E\).
    For all \(p>1\) sufficiently close to \(1\), the space \(Y=Y_p(E)\)
    satisfies \(\ell_1^{2m-1}\nfrin Y\) and \(R(Y)\) contains an isometric copy of \(E\).
  \end{theorem}

  \begin{proof}
    Only the first assertion remains to be proved.
    Put \(N=2m-1\).
    Suppose that \(\ell_1^N\frin Y_p(E)\) for a sequence \(p\downarrow1\).
    Take \(\delta\) as in~\eqref{B} and apply Lemma~\ref{blocks} with \(\eta=m\delta\).
    Applying~\eqref{B} to the first and last \(m\) vectors
    and reversing all signs in the second sum if necessary,
    we obtain a single \(\sigma\in\sgnset\) such that
    \[
      \Big\| \sum_{i=1}^m \sigma_i v_i \Big\| \leq m(1-\delta),\qquad
      \Big\| \sum_{i=m}^N \sigma_i v_i \Big\| \leq m(1-\delta).
    \]
    If \(j\geq m\), the first sum in~\eqref{cut} has norm at most \(m(1-\delta)+j-m=j-m\delta\).
    If \(j<m\), the second sum has norm at most \(N-j-m\delta\).
    In either case the left-hand side of~\eqref{cut} is at most \(N-m\delta\), a contradiction.
  \end{proof}

  \begin{corollary}
    For every \(k\geq1\) there is a separable Banach space \(X_k\)
    such that \(R^k(X_k)\ne0\) and \(\ell_1^{2^k+1}\nfrin X_k\).
    In particular,
    \[ X_2^{**}/X_2\ \text{is non-reflexive},\qquad \ell_1^4 \frin X_2,\qquad \ell_1^5 \nfrin X_2. \]
  \end{corollary}

  \begin{proof}
    Put \(X_0=\R\).
    Since \(\ell_1^2\nfrin X_0\) and \(2(2^j+1)-1=2^{j+1}+1\),
    successive applications of the theorem give spaces \(X_{j+1}=Y_{p_j}(X_j)\)
    such that \(X_j\) embeds isometrically into \(R(X_{j+1})\)
    and \(\ell_1^{2^{j+1}+1}\nfrin X_{j+1}\).
    Each \(X_j\) is separable by the definition of \(Y_p(E)\).

    Recall that \(R\) preserves isomorphic embeddings \cite[proof of Proposition~4]{DJL}.
    Indeed, if \(U\) is a closed subspace of \(V\),
    identify \(U^{**}\) with \(U^{\perp\perp}\) in \(V^{**}\).
    For \(z\in U^{**}\) and \(v\in V\),
    the Hahn--Banach theorem gives \(\operatorname{dist}(v,U)\leq\|J_Vv-z\|\).
    Hence \(\operatorname{dist}(z,J_U(U))\leq2\operatorname{dist}(z,J_V(V))\).
    This proves the assertion for inclusions
    and the general case follows by factoring through the range.
    Thus \(R^j(X_j)\) embeds into \(R^{j+1}(X_{j+1})\), so \(R^k(X_k)\ne0\).
    Finally, \(\ell_1^4\frin X_2\) by~\cite[Corollary~1]{DL}.
  \end{proof}

  \medskip
  \noindent\textbf{Comparison with Farahat's norm.}
  We conclude by comparing the norm in~\eqref{norm}
  with the norm of \(J_p(E)\) introduced by Farahat~\cite{F}.
  The two norms on \(c_{00}(E)\) are equivalent.
  The distinction matters since finite representability
  of \(\ell_1^m\) for fixed \(m\) depends on the norm.

  For \(z\in c_{00}(E)\), put \(h(z)=\|z\|_\infty\) and \(\TV(z)=\sum_{n\geq1}\|z_{n+1}-z_n\|\).
  In the notation of~\cite[(1.1) and (1.2)]{F}, we have
  \[
    [x]_p^p = \inf_{x=\sum_{j=1}^r z_j}
      \sum_{j=1}^r \frac{\TV(z_j)}{h(z_j)} (H_j^p-H_{j+1}^p),
    \qquad
    \|x\|_{J_p} = \inf_{x=\sum_j w_j} \sum_j [w_j]_p,
  \]
  where \(H_j=\sum_{\ell=j}^r h(z_\ell)\), \(H_{r+1}=0\)
  and both infima are taken over finite decompositions, omitting zero terms.

  Fix a decomposition \(x=\sum_{j=1}^r z_j\).
  For \(2H_j\leq t\), every increment of \(\sum_{\ell=j}^r z_\ell\) has norm at most \(t\).
  Since \(\phi_t(s)\leq(s-t)_+\), we obtain \(V_t(x)\leq\sum_{2H_j>t}\TV(z_j)\).
  Integrating with respect to \(\mu_p\) gives
  \[ \|x\|_{Y_p}^p \leq \frac{2^{p-1}}{(p-1)c_p} \sum_j \TV(z_j) H_j^{p-1}. \]
  Since \(h(z_j)H_j^{p-1}\leq H_j^p-H_{j+1}^p\),
  taking the infimum gives \(\|x\|_{Y_p}\leq C_p[x]_p\).
  By the triangle inequality, \(\|x\|_{Y_p}\leq C_p\|x\|_{J_p}\).

  \newpage
  Conversely, let \(M_t(x)\) be the largest number
  of disjoint intervals \(I\) with \(\|\Delta_Ix\|>t\).
  For \(x\ne0\) put \(t_j=2^{-j}h(x)\), \(j\geq0\).
  Starting with \(s_j(n)=0\) past the support of \(x\) and proceeding backwards,
  let \(s_j(n)=s_j(n+1)\) if \(\|x_n-s_j(n+1)\|\leq t_j\) and \(s_j(n)=x_n\) otherwise.
  Then \(\|x-s_j\|_\infty\leq t_j\).
  Let \(n_0=1+\max\operatorname{supp}x\) and let \(n_1>\cdots>n_r\)
  be the indices at which \(s_j(n)\ne s_j(n+1)\).
  Since \(\|x_{n_i}-x_{n_{i-1}}\|>t_j\) and the intervals \([n_i,n_{i-1})\)
  are disjoint, \(r\leq M_{t_j}(x)\).

  Since \(s_0=0\) and \(s_j=x\) for all sufficiently large \(j\),
  we have \(x=\sum_{j\geq1} z_j\), where \(z_j=s_j-s_{j-1}\).
  Clearly \(h(z_j)\leq3t_j\) and \(H_j\leq6t_j\).
  Also, \(z_j\) has at most \(2M_{t_j}(x)\) jumps, each of norm at most \(6t_j\).
  Using \(H_j^p-H_{j+1}^p\leq p h(z_j)H_j^{p-1}\), we get
  \[
    \|x\|_{J_p}^p \leq [x]_p^p
      \lesssim_p \sum_{j\geq1} t_j^p M_{t_j}(x)
      \lesssim_p \int_0^\infty t^{p-1} M_t(x)\,dt
      \lesssim_p \|x\|_{Y_p}^p.
  \]
  The last two inequalities follow by integrating over \([t_{j+1},t_j]\)
  and by observing that \(V_{t/2}(x)\geq(t/4)M_t(x)\), respectively.

  Finally, let \(x=(e,-e,0,\ldots)\), where \(\|e\|=1\).
  Taking the one-term decomposition of \(x\) in the definition of \([x]_p\)
  and the two successive increments in~\eqref{norm}, we obtain
  \[ \|x\|_{J_p}^p \leq 3 < 2^p+1 = \|x\|_{Y_p}^p. \]

\end{document}